\documentclass[11pt]{article} 
\usepackage[utf8]{inputenc}
\usepackage{caption,graphicx,amsmath,amsthm,amssymb, authblk,xcolor,enumitem,subfigure,float,verbatim,hyperref,pgfplots,bibentry,mathtools,soul,isomath, cancel}
\usepackage{mathrsfs}
\usepackage{indentfirst}
\usepackage{nccmath}
\graphicspath{ {images/} }
\usepackage{multicol, MnSymbol}
\usepackage{graphicx,amsmath,amssymb,amsthm,marvosym,tikz,fontenc}
\usetikzlibrary{backgrounds}
\usetikzlibrary{patterns, shapes.misc, positioning}
\usepackage{pgfplots}
\pgfplotsset{width=10cm,compat=1.9,tick scale binop=\times}
\usepackage{indentfirst}
\usepackage[a4paper,bindingoffset=0.2in,%
left=0.8in,right=1in,top=1.2in,bottom=1.2in,%
footskip=.25in]{geometry}
\usepackage{relsize}
\usepackage[english]{babel}
\allowdisplaybreaks
\theoremstyle{plain}
\newtheorem{theorem}{Theorem}[section]
\newtheorem{lemma}[theorem]{Lemma}

\date{}
\begin{document}
\title
{\bf{On the Extremal Eccentricity Spectral Spread of  Graphs}}
\author {\small Anjitha Ashokan
\footnote{anjithaashokan1996@gmail.com}   and Chithra A V
\footnote{chithra@nitc.ac.in} \\ \small Department of Mathematics, National Institute of Technology Calicut,\\
\small Kerala, India-673601}
\date{}
\maketitle
\begin{abstract}
 The eccentricity matrix $\epsilon(G)$ of a connected graph $G$ is obtained from its distance matrix by retaining only the largest non-zero entries in each row and each column, and setting all remaining entries to zero. The eccentricity spectral spread of $G$ is defined as the difference between the largest and smallest eigenvalues of $\epsilon(G)$. In this paper, we characterize the unique graphs attaining the minimum and second-minimum eccentricity spectral spreads in the class of weak-windmill graphs.
\end{abstract}
\section{Introduction}
 Let $G$ be a simple connected graph  of order $n$ with vertex set $V(G)$ and edge set $E(G).$ For $u,v\in V(G),$ the \textit{distance} between $u$ and $v,$ denoted by $d(u,v),$ is the length of the shortest path from $u$ to $v.$  \textit{Distance matrix} of $G$ is the $n\times n$ matrix $D(G)=(d(u,v))_{u,v\in V(G)}.$ The \textit{eccentricity} $e(u),$ of a vertex $u\in V(G)$ is the given by $e(u)=\max \{d(u,v): v\in V(G)\}.$ The matrix, $\epsilon(G)=(\epsilon_{uv}),$ where 
\begin{equation*}
  \epsilon_{uv}=\begin{cases}
            d(v_{i},v_{j}) & \text{ if } d(v_{i},v_{j})=\min\{e(v_{i}),e(v_{j})\},\\
            0 &\text{ otherwise,}
            \end{cases}
\end{equation*}
is known as the \textit{eccentricity matrix} of $G$ \cite{zbMATH06987801}.  $\epsilon(G)$ can be obtained from the distance matrix $D(G)$ by retaining the largest distances in each row and each column and replacing the remaining entries with zeros. 
 Since $\epsilon(G)$ is a real symmetric matrix, all of its eigenvalues are real. We order them as $\lambda_{1}(\epsilon(G))\geq \lambda_{2}(\epsilon(G))\geq \cdots \geq \lambda_{n}(\epsilon(G)).$
 The largest eigenvalue $\lambda_{1}(\epsilon(G)),$ is called
the \textit{eccentricity spectral radius} of $G.$ 

For $M\in \mathbb{M}_{n\times n}(\mathbb{C})$, the diameter of the spectrum of $M$ is called the \textit{spectral spread}, denoted by $S_{M},$ that is $S_{M}=\max_{i,j}|\lambda_{i}(M)-\lambda_{j}(M)|,$ where the maximum is taken over all pair of eigenvalues of $M.$ 
The \textit{spectral spread} of a real symmetric matrix is the difference between its largest and least eigenvalues, which has applications in combinatorial optimization problems \cite{finke1987quadratic}.  There is a vast literature on the spectral spread of  different  graph matrices, \cite{zbMATH01658464,zbMATH06575690, zbMATH07596746, zbMATH07355975}.  

In recent years, the spectral properties of the eccentricity matrix have attracted considerable attention. Several studies in this area have focused on characterizing graphs whose eccentricity eigenvalues lie in specified intervals, identifying extremal graphs with respect to spectral parameters such as spectral radius and energy, and establishing spectral orderings within various graph families \cite{zbMATH08028614,zbMATH07726909, zbMATH08115120, zbMATH07904907}.

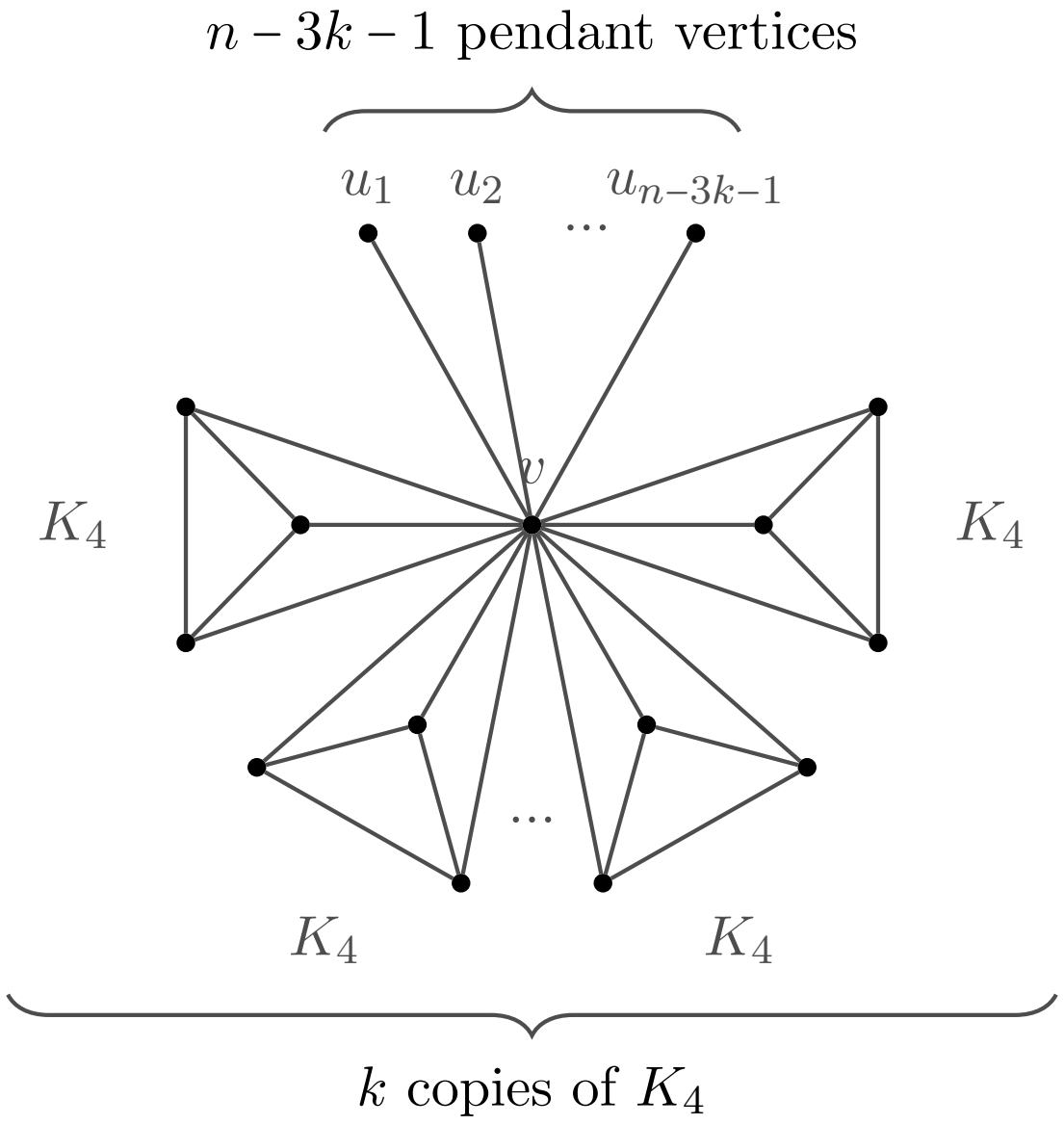
\begin{figure}[H]
 \centering
 
\begin{tikzpicture}[scale=0.75,
  vtx/.style={circle, draw=black, fill=black, minimum size=1mm, inner sep=0pt},
  cen/.style={circle, draw=black, fill=black, minimum size=1mm, inner sep=0pt},
  pend/.style={circle, draw=black, fill=black, minimum size=1mm, inner sep=0pt},
  every path/.style={thick, black!70}
]

\node[cen, label={[label distance=0.8mm]above:$v$}] (v) at (0,0) {};

\node[vtx] (a1) at (-3.17, 1.08) {};
\node[vtx] (a2) at (-3.17,-1.08) {};
\node[vtx] (a3) at (-2.12, 0)    {};

\node[vtx] (b1) at (-0.65,-3.28) {};
\node[vtx] (b2) at (-2.52,-2.22) {};
\node[vtx] (b3) at (-1.05,-1.83) {};

\node[vtx] (c1) at ( 0.65,-3.28) {};
\node[vtx] (c2) at ( 2.52,-2.22) {};
\node[vtx] (c3) at ( 1.05,-1.83) {};

\node[vtx] (d1) at ( 3.17, 1.08) {};
\node[vtx] (d2) at ( 3.17,-1.08) {};
\node[vtx] (d3) at ( 2.12, 0)    {};

\node[pend, label=above:{$u_1$}] (u1) at (-1.5,2.67) {};
\node[pend, label=above:{$u_2$}] (u2) at (-0.5,2.67) {};
\node[pend, label=above:{$u_{n-3k-1}$}] (un-3k-1) at ( 1.5,2.67) {};

\foreach \x/\y/\z in {a1/a2/a3, b1/b2/b3, c1/c2/c3, d1/d2/d3}{
  \draw (v)--(\x) (v)--(\y) (v)--(\z)
        (\x)--(\y) (\x)--(\z) (\y)--(\z);
}

\draw (v)--(u1) (v)--(u2) (v)--(un-3k-1);

\node at (0.5,2.67) {$\cdots$};
\node at (0,-2.75)  {$\cdots$};

\node at (-4.2, 0)    {$K_4$};
\node at ( 4.2, 0)    {$K_4$};
\node at (-1.9,-3.8)  {$K_4$};
\node at ( 1.9,-3.8)  {$K_4$};

\draw[decorate, decoration={brace, mirror, amplitude=8pt}, black!70]
  (-4.8,-4.3) -- (4.8,-4.3)
  node[midway, below=10pt, black] {$k$ copies of $K_4$};

\draw[decorate, decoration={brace, amplitude=8pt}, black!70]
  (-1.9,3.6) -- (1.9,3.6)
  node[midway, above=10pt, black] {$n-3k-1$ pendant vertices};
 \end{tikzpicture}
  \caption{The weak windmill graph $Wd_{n,k}^{3}$}
 \label{fig:weak-windmill}
 \end{figure}

Let $s \ge 2$ and $k \ge 0$ be integers. A \emph{Windmill graph} is the graph
obtained by identifying one vertex from each of $k$ pairwise disjoint copies of
the complete graph $K_{s+1}$ into a single common vertex. In this article we consider a
natural generalization of windmill graphs by attaching pendant vertices to the
identified vertex. We refer to the resulting graphs as \emph{weak-windmill graphs}.
\\
Formally, let $n$ and $s$ be positive integers and let
$0 \le k \le \left\lfloor \frac{n-1}{s} \right\rfloor$, where $\left\lfloor .\right\rfloor$ denotes the greatest integer function. The weak-windmill graph $Wd_{n,k}^{s}$ is the graph on $n$ vertices, constructed by taking $k$ pairwise disjoint copies of $K_{s+1}$ and identify one vertex from each copy into a single vertex $v$. Then attach $n-ks-1$ pendant vertices to $v$. 
The graph $Wd_{n,k}^{s}$ is uniquely determined, up to isomorphism, by the parameters $n$, $k$ and $s$.
The graph $Wd_{n,k}^{3}$ is shown in Figure~\ref{fig:weak-windmill}.
Every weak-windmill graph is a connected induced subgraph of a windmill
graph, which motivates the name. For $s=2$, the graphs $Wd_{n,k}^{2}$ are  known as weak-friendship graphs \cite{zbMATH07683135}.

The graph $Wd_{n,k}^{s}$ can be equivalently described as follows:
 It is the join of $P_1$ and $kK_s \cup (n-ks-1)P_1.$
  Alternatively, it is the coalescence, at a common vertex, of $k$ copies of
  $K_{s+1}$ and $n-ks-1$ copies of $P_2$.
  For positive integers $n$ and $s\geq 2$, let
  $$\mathcal{W}d_{n}^{s}:=\biggl\{ Wd_{n,k}^{s}:0\leq k\leq \left\lfloor \frac{n-1}{s} \right\rfloor \biggr\},$$
denote the family of all weak-windmill graphs on $n$ vertices.

The \textit{eccentricity spectral spread} of $G$ \cite{zbMATH07843499}  is 
defined as $S_{\epsilon}(G)=\lambda_{1}(\epsilon(G))-\lambda_{n}(\epsilon(G)).$
The eccentricity spectral spread has been explored only sparsely: to the best of our knowledge, the only existing contributions are \cite{zbMATH07776306, zbMATH07843499}.
In this paper, we characterize the unique graphs attaining the smallest and the second smallest eccentricity spectral spread within the class $\mathcal{W}d_{n}^{s}$. In~\cite{zbMATH07776306}, the extremal graphs attaining the smallest and the second smallest eccentricity spectral spread were determined in the class of weak friendship graphs of a
given order. 
Since weak friendship graphs arise as the special case $s=2$ of the family  $\mathcal{W}d_{n}^{s}$, the results  in~\cite{zbMATH07776306} follow as a special case of our results.
\section{The Smallest Eccentricity Eigenvalue of the Weak Windmill Graphs}
To describe the eccentricity matrix of $Wd_{n,k}^{s}$, we use the following notation. Let $J_{p\times q}$, $O_{p\times q}$, and $I_p$ denote the $p\times q$ all-one matrix, the $p\times q$ zero matrix, and the identity matrix of order $p$, respectively. For $A=(a_{ij})\in M_{m\times n}(\mathbb{R})$ and $B\in M_{p\times q}(\mathbb{R})$, the Kronecker product $A\otimes B$ of $A$ and $B$  is the $mp\times nq$ block matrix whose $(i,j)$-th block is $a_{ij}B$.
\begin{lemma}\label{least eigenvalue of weak windmill graph}
  For $n\geq 5,$ and $2\leq k\leq \frac{n-1}{s},$ $\lambda_{n}\big( Wd_{n,k}^s\big)=-2s.$   
\end{lemma}
\begin{proof}
    Let $v$ be the vertex of maximum degree, $V_{1}$ be the set of non- pendant neighbors of $v,$ and $V_{2}$  be the set of pendant neighbors of $v$ in $Wd_{n,k}^{s}.$ Then, $|V_{1}|=sk$, $|V_{2}|=n-sk-1.$ Thus, $V\big( Wd_{n,k}^{s}  \big)=\{v\}\cup V_{1}\cup V_{2}.$
We consider the following two cases,\\
\textbf{Case 1:} $n-ks-1>0.$ In this case, the eccentricity matrix of $Wd_{n,k}^{s}$ is given by
\begin{equation*}
\epsilon(Wd_{n,k}^{s})=\begin{pmatrix}
    0_{1\times 1}&J_{1\times sk} & J_{1\times n-sk-1}\\
    J_{sk\times 1}&2(J_{k\times k}-I_{k\times k})\otimes J_{s\times s}&2J_{sk\times n-sk-1}\\
    J_{n-sk-1\times 1}&2J_{n-sk-1\times sk}&2(J-I)_{n-ks-1\times n-ks-1}
\end{pmatrix}.
\end{equation*}
   For $i=1,2,3,\ldots,k,$ consider the vector 
$$x^{(it)}=(x,x_{1,1},x_{1,2},\ldots,x_{1,s},x_{2,1},x_{2,2},\ldots,x_{2,s},\cdots,x_{k,1},x_{k,2},\ldots,x_{k,s},y_{1},y_{2},\ldots, y_{n-ks-1}),$$
where $x_{i1}=1,$ $x_{it}=-1,$ for $2\leq t \leq s,$ and all other coordinates of $x^{(it)}$ are zero.
  Then, $$\epsilon(Wd_{n,k}^{s})x^{(it)}=0.$$ Consequently, $0$ is an eigenvalue of $\epsilon(Wd_{n,k}^{s})$ with multiplicity at least $k(s-1).$\\

Next,  for $j=2,3,\ldots,n-ks-1,$ consider the vector 
  $$Z^{(j)}=(z_{1},z_{1,1},z_{1,2},\ldots,z_{1,s},z_{2,1},z_{2,2},\ldots,z_{2,s},\cdots,z_{k,1},z_{k,2},\ldots, z_{k,s},w_{1},w_{2},\ldots, w_{n-ks-}),$$
 where $w_{1}=1, w_{j}=-1,$ and all  other coordinates are zero. Then, $$\epsilon(Wd_{n,k}^{s})Z^{(j)}=-2Z^{(j)}.$$ Hence, $-2$ is an eigenvalue of $\epsilon(Wd_{n,k}^{s})$ with multiplicity at least $n-ks-2.$\\
 Now consider the matrix,
$$Q_{1}=\begin{pmatrix}
    0_{1\times 1}&sJ_{1\times k}&n-ks-1\\
    J_{k\times 1}&2s(J-I)_{k\times k}&2(n-ks-1)J_{k\times 1}\\
    1_{1\times 1}&2sJ_{1\times k}&2(n-ks-2)
\end{pmatrix}.$$
The matrix $Q_{1}$ is an equitable quotient matrix of $\epsilon(Wd_{n,k}^{s}).$  
By Lemma 2.3.1 in \cite{MR2882891}, every eigenvalues of $Q_{1}$ is also an eigenvalue of  $\epsilon (Wd_{n,k}^{s}).$\\

For $t=3,4, \ldots,k+1,$ consider the vector $$w^{(t)}=(w_{1},w_{2},\ldots,w_{k+2}),$$  where $w_{2}=1,w_{t}=-1,$ and all other coordinates of the the vector $w^{(t)}$ are zero. 
Then, $$Q_{1}w^{(t)}=-2sw^{(t)}.$$
Therefore,  $-2s$ is an eigenvalue of $Q_{1}$ with multiplicity at least $k-1.$ Consequently, $-2s$ is also an eigenvalue of $\epsilon(Wd_{n,k}^{s})$ with multiplicity at least $k-1.$\\
The remaining eigenvalues  of $Q_{1}$ are eigenvalues of its equitable quotient matrix, 
\begin{equation}\label{equitable quotient matrix when n-ks-1>0}
\begin{pmatrix}
    0&ks&n-ks-1\\
    1&(k-1)2s&2(n-ks-1)\\
    1&2ks&2(n-ks-2)
\end{pmatrix}.
    \end{equation}
By  Lemma 2.3.1 in \cite{MR2882891}, 
 the eigenvalues of (\ref{equitable quotient matrix when n-ks-1>0}) are also eigenvalues of $\epsilon(Wd_{n,k}^{s})$. The characteristic polynomial of this matrix (\ref{equitable quotient matrix when n-ks-1>0})  is,
\begin{equation}\label{n-ks-1>0 largest eigenvalue contributing polynomial}
q_{n,k,s}(x)=x^3-(2n-2s-4)x^2+\big(-4s(n-ks-2)-4sk-n+1\big)x-2s(k+n-ks-1).
\end{equation} 
Let $x_{1},x_{2}$ and $x_{3}$ be the roots of $q_{n,k,s}(x)=0,$ then we have
\begin{align*}
q_{n,k,s}(2n)&=14n^2+8n s^2k+14ns+2n+2ks^2+2s-8nsk-2sk>0\\
q_{n,k,s}(0)&=-2s(k+n-ks-1)<0\\
q_{n,k,s}(-1)&=(n-ks-1)(2n+1)-2n+2>0\\
q_{n,k,s}(-2)&=2(3+5n+3sk-8s)>0\\
q_{n,k,s}(-2s)&=2ks^2(-4s+5)-2sk<0.
\end{align*}
The sign conditions imply that, $$2n>x_{1}>0>x_{2}>-1>-2>x_{3}> -2s.$$ Therefore, the distinct eigenvalues of $\epsilon(Wd_{n,k}^{s})$ are $x_{1}, 0 ,x_{2}, -2, x_{3}$ and $-2s.$ In particular, the smallest eigenvalue is, $\lambda_{n}\big( Wd_{n,k}^{s}\big)=-2s.$\\
\textbf{Case 2:} $n-ks-1=0.$ Then, 
$$\epsilon\big( Wd_{n,k}^{s}\big)=\begin{pmatrix}
     0&J_{1\times sk} \\
    J_{sk\times 1}&2(J_{k\times k}-I_{k\times k})\otimes J_{s\times s}
\end{pmatrix}.$$
 For $i=1,2,3,\ldots,k,$ consider the vector 
$$x^{(ij)}=(x_{1},x_{1,1},x_{1,2},\ldots,x_{1,s},x_{2,1},x_{2,2},\ldots,x_{2,s},\cdots,x_{k,1},x_{k,2},\ldots,x_{k,s}),$$
such that $x_{i1}=1,$ $x_{ij}=-1,$ for $2\leq j \leq s,$ and all other coordinates of $x^{(ij)}$ are zeros.
  Then, $\epsilon(G)x^{(ij)}=0.$ Thus, $0$ is an eigenvalue of $\epsilon(G)$ with multiplicity at least $k(s-1).$\\
 For $j=2,3,\ldots,n-ks-1,$ consider the vector 
  $$Z^{(j)}=(z_{1},z_{1,1},z_{1,2},\ldots,z_{1,s},z_{2,1},z_{2,2},\ldots,z_{2,s},\cdots,z_{k,1},z_{k,2},\ldots, z_{k,s}),$$
 such that $w_{1}=1, w_{j}=-1,$ and all  other coordinates of $Z^{(j)}$ are zeros. Then, $\epsilon(G)Z^{(j)}=-2Z^{(j)}.$
 The remaining eigenvalues of $\epsilon(G)$ are determined by the eigenvalues of the corresponding equitable quotient matrix,
$$Q_{2}=\begin{pmatrix}
    0&sJ_{1\times k}\\
    J_{k\times 1}&2s(J-I)_{k\times k}\\
   \end{pmatrix}.$$
For $t=3,\ldots,k+1,$ consider the vector $$w^{(t)}=(w_{1},w_{2},\ldots,w_{k+1}),$$  such that $w_{2}=1,w_{t}=-1,$ and all other coordinates of the  vector $w^{(t)}$ are zeros. 
Then, $Q_{2}w^{(t)}=-2sw^{(t)}.$
Thus, $-2s$ is an eigenvalue of $Q_{2}$ with multiplicity at least $k-1.$ Hence, by Lemma 2.3.1 in \cite{MR2882891}, $-2s$ is an eigenvalue of $\epsilon(G)$ with multiplicity at least $k-1.$
The remaining eigenvalues of $Q_{2}$ are the eigenvalues of its equitable quotient matrix 
\begin{equation}\label{equitable quotient matrix when n-ks-1=0}
\begin{pmatrix}
    0&ks\\
    1&(k-1)2s
\end{pmatrix}.
\end{equation} 
By Lemma 2.3.1 in \cite{MR2882891}, the eigenvalues of (\ref{equitable quotient matrix when n-ks-1=0}) are eigenvalues of $\epsilon(G).$
The characteristic polynomial of (\ref{equitable quotient matrix when n-ks-1=0}) is, 
\begin{equation}\label{n-ks-1=0 largest eigenvalue contributing polynomaial}
r_{k,s}(x)=x^2-2s(k-1)x-ks.
\end{equation} 
Let $y_{1}, y_{2}$ be the roots of $r_{k,s}(x)=0.$ Since $k\geq 2,$ we have
\begin{align*}
    r_{k,s}(2sk)&=ks(4s-1)>0\\
    r_{k,s}(0)&=-ks<0\\
    r_{k,s}(-1)&=1+s(k-2)>0 
\end{align*}
Thus, $2sk>y_{1}>0>y_{2}>-1,$ and the distinct eigenvalues of $Wd_{n,k}^{s}$ are $y_{1}, 0, y_{2}, -2s,$ implying that, $\lambda_{n}\big( Wd_{n,k}^{s}   \big)=-2s.$\\
Combining Cases 1 and 2, we have $\lambda_{n}\big( Wd_{n,k}^{s}   \big)=-2s.$
\end{proof}
In \cite[Theorem 3.4]{zbMATH07404823}, Patel et al. characterized the positive roots associated with the eccentricity matrix of a graph obtained by the coalescence
$$G = K_{a_1} * K_{a_1} * K_{a_2} * \cdots * K_{a_m},$$
where $*$ denotes the coalescence of graphs. Since the only complete graphs occurring in a weak windmill graph are $K_2$ and $K_{s+1}$, every weak windmill graph is of this form, in particular, it follows that the eccentricity matrix of a weak windmill graph has exactly one positive eigenvalue. The same conclusion is also obtained directly from the proof of Lemma~\ref{least eigenvalue of weak windmill graph}.  We record this fact in the following Lemma.
\begin{lemma}
    Let $n\geq 5,$ and $2\leq k < \frac{n-1}{s}.$ Then,  $\lambda_{1}(Wd_{n,k}^{s})$ is the unique positive eigenvalue of the matrix, $\epsilon(Wd_{n,k}^{s}).$ Moreover, $\lambda_{1}\big(Wd_{n,k}^{s} \big)<2n.$
\end{lemma}
\begin{lemma}\label{lem:charpoly-max-complete}
Let $n\geq 5.$
    \begin{enumerate}
         \item If $n-ks-1>0,$ $\lambda_{1}(Wd_{n,\left\lfloor \frac{n-1}{s}\right\rfloor }^{s})$ is the unique positive root of the polynomial,
         \begin{equation}\label{char polynomial when n-ks-1>0, and k= [(n-1)/s] that is maximum complete graphs}
         f_{n,s}(x)=x^3-(2n-2s-4)x^2+\Big(-4s(n-\left\lfloor \frac{n-1}{s} \right\rfloor s-2)-4s\left\lfloor \frac{n-1}{s} \right\rfloor-n+1\Big)x-2s\Big(\left\lfloor \frac{n-1}{s} \right\rfloor +n-\left\lfloor \frac{n-1}{s} \right\rfloor s -1\Big).
         \end{equation}
        \item If $n-ks-1=0,$ $\lambda_{1}(Wd_{n,\frac{n-1}{s}}^{s})$ is  $(n-s-1)+\sqrt{n^{2}-(2s+1)n+2s+s^2},$ the unique positive root of the polynomial, 
        \begin{equation}\label{char polynomial when n-ks-1=0, that is maximum complete graphs}
        g_{n,s}(x)=x^2-2(n-s-1)x-(n-1).
        \end{equation}
        \item The characteristic polynomial of the eccentricity matrix of $Wd_{n,1}^{s}$ is, $P_{\epsilon}(Wd_{n,1}^{s},x)=x^{s-1}(x+2)^{n-s-2} h_{n,s}(x),$ where 
        \begin{equation}\label{characterictic polynomial when only one complete grap}
            h_{n,s}(x)=x^{3}-(2n-2s-4)x^2+\big(-4s(n-s-2)-4s-n+1\big)x-2s(n-s).
            \end{equation}
    \end{enumerate}
\end{lemma}

\section{The Eccentricity Spectral Spread of Weak Windmill Graphs}
 We denote the star graph  $K_{1,n-1}$ by $Wd_{n,0},$   and the spectral spread of a graph $G$ with respect to its distance matrix by $S_{D}(G).$ In this section, we characterize the graphs in the class $\mathcal{W}d_{n}^{s}$   that attain the minimum and second minimum eccentricity spectral spreads.
\begin{lemma}[\textnormal{\cite{zbMATH06096029}},Theorem 3.9]\label{distance spread for star graph}
  Let $G$ be a tree of order $n\geq 3.$ Then, $S_{D}(G)\geq n+\sqrt{n^2-3n+3},$ with equality if and only if $G\cong Wd_{n,0}$. 
\end{lemma}
Since $\epsilon(Wd_{n,0})=D(Wd_{n,0}),$ by Lemma \ref{distance spread for star graph} we have, $S_{\epsilon}\big( Wd_{n,0} \big)= n+\sqrt{n^2-3n+3}.$


\begin{theorem}\label{spread of weak windmill graphs with k=0 and k=n-1/s}
    For $n\geq 5,$ $S_{\epsilon}\big(Wd_{n,0}\big)< S_{\epsilon}\big(Wd_{n,  \left\lfloor \frac{n-1}{s}\right\rfloor }^{s}\big).$
\end{theorem}
\begin{proof}
    By Lemma \ref{distance spread for star graph}, we have $S_{\epsilon}(Wd_{n,0})=n+\sqrt{n^2-3n+3}.$
Also, Lemma \ref{least eigenvalue of weak windmill graph}, we have,
$\lambda_{n}(Wd_{n,\left\lfloor\frac{n-1}{s}\right\rfloor})=-2s.$ Thus, to prove the result, we only need to show that 
$\lambda_{1}(Wd_{n,\left\lfloor \frac{n-1}{s}\right\rfloor}^{s})>\zeta_{n,s},$
where $\zeta_{n}=n-2s+\sqrt{n^2-3n+3}.$
There are two cases. \\ 

\textbf{Case 1:} $n-ks-1>0.$ By Lemma \ref{lem:charpoly-max-complete}, $\lambda_{1}(Wd_{n,\left\lfloor\frac{n-1}{s}\right\rfloor}^{s})$ is the unique positive root of  (\ref{char polynomial when n-ks-1>0, and k= [(n-1)/s] that is maximum complete graphs}), and we get
\begin{align*}
    f_{n,s}(\zeta_{n,s})=&\zeta_{n,s}\big( -n+4+\sqrt{n^2-3n+3}\big)+\zeta_{n,s}\big( -4sn+4s^2\left\lfloor \frac{n-1}{s}\right\rfloor+8s-4s\left\lfloor \frac{n-1}{s}\right\rfloor-n+1 \big)\\&-2s\left\lfloor \frac{n-1}{s} \right\rfloor-2ns+2s^2\left\lfloor \frac{n-1}{s} \right\rfloor+2s.\\
 \end{align*}
Since $\zeta_{n,s}>0,$ $-n+4+\sqrt{n^2-3n+3}<0,$ $-4sn+4s^2\left\lfloor \frac{n-1}{s}\right\rfloor<0,$ $8s-4s\left\lfloor \frac{n-1}{s}\right\rfloor<0,$ and  $-2ns+2s^2\left\lfloor \frac{n-1}{s} \right\rfloor<0,$ we have $f_{n,s}(\zeta_{n,s})<0.$ 
Thus, $\zeta_{n,s}<\lambda_{1}(Wd_{n,\left\lfloor \frac{n-1}{s}\right\rfloor}^{s}).$

\textbf{Case 2:} $n-ks-1=0.$
We have $n\geq 5,$ by Lemma \ref{lem:charpoly-max-complete}, $\lambda_{1}(Wd_{n,\frac{n-1}{s}}^{s})$ is the only  positive root of (\ref{char polynomial when n-ks-1=0, that is maximum complete graphs}), and  we get,
\begin{align*}
  g_{n,s}(\zeta_{n,s})=&2(s-1)\big(n-2-\sqrt{n^2-3n+3}\big)<0.
\end{align*}
Thus, $\zeta_{n,s}<\lambda_{1}(Wd_{n,\frac{n-1}{s}}^{s}).$
\end{proof}

\begin{lemma}\label{spectral radius in monotonic order for k between 3 and (k-1)/s}
  $\lambda_{1}(Wd_{n,k}^{s})<\lambda_{1}(Wd_{n, k-1}^{s}),$ for all $n \geq 7$ and $3\leq k \leq \left\lfloor \frac{n-1}{s}\right\rfloor.$    
\end{lemma}
\begin{proof}
  \textbf{Case 1:} $n-ks-1>0.$
By Lemma \ref{least eigenvalue of weak windmill graph}, $\lambda_{1}(Wd_{n,k}^{s})$ is the unique positive root of the polynomial (\ref{n-ks-1>0 largest eigenvalue contributing polynomial}).
Then, for $3\leq k< \frac{n-1}{s}$ we can see, 
\begin{align*}
 q_{n,k,s}(x)-q_{n,k-1,s}(x)=&2s(s-1)(2x+1)> 0, \text{ for } x> 0.   
\end{align*}
Thus, \begin{align*}
    q_{n,k,s}(\lambda_{1}(Wd_{n,k-1}^{s}))>q_{n,k-1,s}(\lambda_{1}(Wd_{n,k-1}^{s}))=0.
\end{align*}
Since $\lambda_{1}(Wd_{n,k}^{s})$ is the unique   positive root of $q_{n,k,s}(x),$
$$ \lambda_{1}(Wd_{n,k}^{s})<\lambda_{1}(Wd_{n,k-1}^{s}).$$

\textbf{Case 2:} $n-ks-1=0.$
By Lemma \ref{lem:charpoly-max-complete}, we have,
$\lambda_{1}(Wd_{n,k}^s)=(n-s-1)+\sqrt{n^2-(2s+1)n+2s+s^2}$, and $\lambda_{1}(Wd_{n,k-1}^{s})$ is the only  positive root of the polynomial (\ref{n-ks-1>0 largest eigenvalue contributing polynomial}),
\begin{align*}
   q_{n,k-1,s}(x)=x^3-(2n-2s-4)x^2+(-4s^{2}+8s-5n+5)x-2(n-1)+2s-2s^2. 
\end{align*}
Now \begin{align*}
   q_{n,k-1,s}(\lambda_{1}(Wd_{n,k}^{s}))&=2s(1-s)(1+2\lambda_{1}(Wd_{n,k}^{s}))<0.
\end{align*}
Since, $\lambda_{1}(Wd_{n,k-1}^{s})$ is the unique positive root of $q_{n,k-1,s}(x),$ we have, $$\lambda_{1}(Wd_{n,k}^{s})<\lambda_{1}(Wd_{n,k-1}^{s}).$$

\end{proof}
The following theorem is a consequence of Lemmas \ref{least eigenvalue of weak windmill graph} and  \ref{spectral radius in monotonic order for k between 3 and (k-1)/s}.
\begin{theorem}\label{ordering of spread of weakwindmill gphs 3 to n-2/s}
    For all $n \geq 7$ and $3\leq k \leq \left\lfloor \frac{n-1}{s}\right\rfloor,$ $S_{\epsilon}(Wd_{n,k}^{s})<S_{\epsilon}(Wd_{n, k-1}^{s}).$
    \end{theorem}

Combining  Theorems \ref{spread of weak windmill graphs with k=0 and k=n-1/s} and   \ref{ordering of spread of weakwindmill gphs 3 to n-2/s}, for all $n \geq 7,$ the graphs in $\mathcal{W}d_{n}^{s} \left. \right\backslash \{Wd_{n,1}^{s}\}$ 
can be arranged monotonically with respect to their eccentricity spectral spread. 
Specifically, we have:$$S_{\epsilon}(Wd_{n,0}) < S_{\epsilon}\left(Wd_{n,\left\lfloor \frac{n-1}{s}\right\rfloor}^{s}\right) < S_{\epsilon}\left(Wd_{n,\left\lfloor \frac{n-1}{s}\right\rfloor-1}^{s}\right) < \cdots < S_{\epsilon}(Wd_{n,3}^s) < S_{\epsilon}(Wd_{n,2}^s).$$In what follows, we determine the precise position of $S_{\epsilon}(Wd_{n,1}^{s})$ within this ordering.\\
For $s=2,$  the  Proposition 3.2  in \cite{zbMATH07776306} gives $$S_{\epsilon}\left(Wd_{n,\left\lfloor \frac{n-1}{2}\right\rfloor}^{2}\right)<S_{\epsilon}(Wd_{n,1}^{2}), \text{ for all } n\geq 5.$$\\
In the following theorem we compare $S_{\epsilon}\left(Wd_{n,\left\lfloor \frac{n-1}{s}\right\rfloor}^{s}\right)$ and $S_{\epsilon}(Wd_{n,1}^{s}),$ for $s\geq 3.$\\



\begin{theorem} \label{comparison of weak windmill graph with one complete graph and maximum complete graphs}
Let $s \geq 3$ and $n \geq 4s^2-5s+3$. Then, 
$ S_{\epsilon}\left(Wd_{n,\left\lfloor\frac{n-1}{s}\right\rfloor}^{s}\right) < S_{\epsilon}(Wd_{n, 1}^{s}). $
\end{theorem}

\begin{proof}
   The characteristic polynomial of $\epsilon(Wd_{n,1}^{s})$ is $x^{s-1}(x+2)^{n-s-2} h_{n,s}(x),$ where 
$h_{n,s}(x)=x^{3}-(2n-2s-4)x^2+\big(-4s(n-s-2)-4s-n+1)x-2s(n-s),$
  by  (\ref{characterictic polynomial when only one complete grap}) in Lemma \ref{lem:charpoly-max-complete}.

Let $x_{1}\geq x_{2}\geq x_{3}$ be the three roots of $h_{n,s}(x)=0.$  We have,
\begin{align*}
    h_{n,s}(2n-3)&=n(2n-7)+6+6s+2s(n(4s-3)-5s)>0\\
    h_{n,s}(2n-2s)&=(n-s)\big( (n-s)(16-8s)+6s-2n+2\big)<0\\
    h_{n,s}(0)&=-2s(n-s)<0\\
    h_{n,s}(-2)&=6(s-1)(n-s-1)>0\\
    h_{n,s}(-2s+\frac{1}{2})&=(2s-1)(n-4s^2+5s-2)-\frac{3}{8}>0\\
    h_{n,s}(-2s)&=-2s(4s-1)(s-1)<0.
\end{align*}
Thus, $2n-3>x_{1}>2n-2s>0>x_{2}>-2>-2s+\frac{1}{2}>x_{3}>-2s.$  The distinct eccentricity  eigenvalues of $Wd_{n,1}^{s}$ are $x_{1},x_{2},x_{3},0$ and $-2,$ implying that $-2s<\lambda_{n}(Wd_{n,1}^{s})<-2s+\frac{1}{2}.$ Let $\gamma=\lambda_{1}(Wd_{n,1}^{s}).$ Then, $S_{\epsilon}(Wd_{n,1}^{s})>\lambda_{1}+2s-\frac{1}{2}.$ By Lemma \ref{least eigenvalue of weak windmill graph}, we have $S_{\epsilon}(Wd_{n,\left\lfloor\frac{n-1}{s}\right\rfloor}^{s})=\lambda_{1}(Wd_{n,\left\lfloor\frac{n-1}{s}\right\rfloor}^{s})+2s.$ To prove the result, we only need to show that $\lambda_{1}(Wd_{n,\left\lfloor\frac{n-1}{s}\right\rfloor}^{s})<\gamma-\frac{1}{2}.$ There are two cases.  \\
\textbf{Case 1}: $n-ks-1>0.$
Note that $\lambda_{1}(Wd_{n,\left\lfloor\frac{n-1}{s}\right\rfloor}^{s})$ is the largest root of $f_{n,s}(x)=0,$ where  $f_{n,s}(x)=x^3-(2n-2s-4)x^2+\Big(-4s(n-\left\lfloor \frac{n-1}{s} \right\rfloor s-2)-4s\left\lfloor \frac{n-1}{s} \right\rfloor-n+1\Big)x-2s\Big(\left\lfloor \frac{n-1}{s} \right\rfloor +n-\left\lfloor \frac{n-1}{s} \right\rfloor s -1\Big)$ as in
(\ref{char polynomial when n-ks-1>0, and k= [(n-1)/s] that is maximum complete graphs}).
It can be seen that
\begin{align}
f_{n,s}(\gamma-\frac{1}{2})&=f_{n,s}(\gamma-\frac{1}{2})-h_{n,s}(\gamma)\notag \\
&=\frac{-3}{2}\gamma^{2}+\gamma\big(-4s^2+4s+2n-\frac{19}{4}+4s^2\left\lfloor \frac{n-1}{s}\right\rfloor-4s\left\lfloor\frac{n-1}{s}\right\rfloor\big)+\notag
\\&\big(-2s^2\left\lfloor\frac{n-1}{s}\right\rfloor -s\left\lfloor\frac{n-1}{s}\right\rfloor-2s^2+4sn-\frac{7}{2}s+n-\frac{5}{8}\big)\label{just before zeta comes in picture in gwmill grphs}.
\end{align}
Let $$\zeta(x)=\frac{-3}{2}x^{2}+x(-4s^2+4s+2n-\frac{19}{4}+4s^2\left\lfloor \frac{n-1}{s}\right\rfloor-4s\left\lfloor\frac{n-1}{s}\right\rfloor)+(-2s^2\left\lfloor\frac{n-1}{s}\right\rfloor -s\left\lfloor\frac{n-1}{s}\right\rfloor-2s^2+4sn-\frac{7}{2}s+n-\frac{5}{8}).$$
We have $\zeta'(x)=-3x+(-4s^2+4s+2n-\frac{19}{4}+4s^2\left\lfloor \frac{n-1}{s}\right\rfloor-4s\left\lfloor\frac{n-1}{s}\right\rfloor).$ \\ Then,
$\zeta'(x)=0,$ implies $x=\frac{(-4s^2+4s+2n-\frac{19}{4}+4s^2\left\lfloor \frac{n-1}{s}\right\rfloor-4s\left\lfloor\frac{n-1}{s}\right\rfloor)}{3}$, say $F$.
Consider \begin{align} 
F-(2n-3)=&\frac{(-4s^2+4s+2n-\frac{19}{4}+4s^2\left\lfloor \frac{n-1}{s}\right\rfloor-4s\left\lfloor\frac{n-1}{s}\right\rfloor)}{3}-(2n-3)\notag \\
 =&\frac{1}{3}\big(4s(s-1)\left\lfloor\frac{n-1}{s}\right\rfloor-4n-4s^2+2s+\frac{17}{4}\big).\label{F-(2n-3)} 
\end{align}
We have, $\left\lfloor \frac{n-1}{s} \right\rfloor>\frac{n-1}{s}-1=\frac{n-1-s}{s}.$
Thus, $4s(s-1)\left\lfloor \frac{n-1}{s} \right\rfloor>4s(s-1)\frac{(n-1-s)}{s}=4(s-1)n-4s^2+4.$\\
Hence, \begin{align}
4s(s-1)\left\lfloor \frac{n-1}{s} \right\rfloor-4n-4s^2+2s+\frac{17}{4}&>4(s-1)n-4s^2+4-4n-4s^2+2s+\frac{17}{4}\notag \\
&=4n(s-2)-8s^2+2s+\frac{33}{4}. \label{n>=4s^2-5s+3 comes to the picture}
\end{align}
Since $ s\geq 3 $   and $ n\geq 4s^2-5s+3,$ (\ref{n>=4s^2-5s+3 comes to the picture})
   becomes  \begin{align*}
       4s(s-1)\left\lfloor \frac{n-1}{s} \right\rfloor-4n-4s^2+2s+\frac{17}{4}>&4(4s^2-5s+3)(s-2)-8s^2+2s+\frac{33}{4}\\
       =&16s^3-60s^2+54s-\frac{63}{4}>0.
   \end{align*}


Thus, (\ref{F-(2n-3)}) becomes, $$F-(2n-3)>\frac{1}{3}(16s^3-60s^2+54s-\frac{63}{4})>0.$$
Therefore, $1<2n-2s<\gamma<2n-3<F.$
Since, $\zeta$ is an increasing function in the interval $(-\infty, F),$
 $$\zeta(\gamma)>\zeta(1)=\frac{-55}{8}-6s^2-\frac{3}{2}s+3n+4sn+s\left\lfloor \frac{n-1}{s}\right\rfloor(2s-5)>0.$$
Hence,   (\ref{just before zeta comes in picture in gwmill grphs}) becomes,       $f_{n,s}(\gamma-\frac{1}{2})=\zeta(\gamma)>0.$
Recall that, $\lambda_{1}(Wd_{n,\left\lfloor\frac{n-1}{s}\right\rfloor}^{s})$ is the only positive root of $f_{n,s}(x).$ Thus, $\gamma-\frac{1}{2}>\lambda_{1}(Wd_{n,\left\lfloor\frac{n-1}{s}\right\rfloor}^{s}).$\\

\textbf{Case 2}: $n-ks-1=0.$
By Lemma \ref{lem:charpoly-max-complete}, 
$\lambda_{1}(Wd_{n,\left\lfloor\frac{n-1}{s}\right\rfloor}^{s})$ is the unique positive root of 
$ g_{n,s}(x)=x^2-2(n-s-1)x-(n-1),$ as in (\ref{char polynomial when n-ks-1=0, that is maximum complete graphs}).
Consider the function, \begin{align*}
    \mu(x)&=g_{n,s}(x-\frac{1}{2})\\
          &=x^2+x(-2n+2s+1)-s+\frac{1}{4}.
\end{align*}
Now, $\mu'(2n-2s)=2n-2s+1>0.$ Therefore, $\mu(x)$ is an increasing function in the interval $(2n-2s,2n-3).$ Therefore, \begin{align*}
    g_{n,s}(\lambda_{1}(Wd_{n,1}^s)-\frac{1}{2})=&\mu(
    \lambda_{1}(Wd_{n,1}^s))>\mu(2n-2s)=g_{n,s}(2n-2s-\frac{1}{2})\\=&2n-3s+\frac{1}{4}>2(4s^2-5s+3)-3s+\frac{1}{4}\\=&s(8s-13)+\frac{25}{4}>0.
\end{align*}
Since $\lambda_{1}(Wd_{n,\left\lfloor\frac{n-1}{s}\right\rfloor}^{s})$ is the only positive eigenvalue of $g_{n,s}(x), $ we get $\lambda_{1}(Wd_{n,\left\lfloor\frac{n-1}{s}\right\rfloor}^{s})<\lambda_{1}(Wd_{n,1}^{s})-\frac{1}{2}.$
\end{proof}

For $n \geq 4s^2-5s+3,$  by Theorems \ref{spread of weak windmill graphs with k=0 and k=n-1/s}, \ref{ordering of spread of weakwindmill gphs 3 to n-2/s} and \ref{comparison of weak windmill graph with one complete graph and maximum complete graphs} we obtain the following ordering relations among the eccentricity spectral spreads of graphs in $\mathcal{W}d_{n}^{s}:$
$$S_{\epsilon}(Wd_{n,0})<  S_{\epsilon}(Wd_{n,\left\lfloor\frac{n-1}{s}\right\rfloor}^{s}) < S_{\epsilon}(Wd_{n,\left\lfloor\frac{n-1}{s}\right\rfloor-1}^{s}) < S_{\epsilon}(Wd_{n,\left\lfloor\frac{n-1}{s}\right\rfloor-2}^{s})< \cdots <  S_{\epsilon}(Wd_{n,3}^{s}) <  S_{\epsilon}(Wd_{n,2}^{s}),$$ 
and $ S_{\epsilon}(Wd_{n,\left\lfloor\frac{n-1}{s}\right\rfloor}^{s})<S_{\epsilon}(Wd_{n,1}^{s}).$

\begin{theorem}
       For $s\geq 2,$  $n \geq 4s^2-5s+3,$ $Wd_{n,0}$ is the unique graph in $\mathcal{W}d_{n}^{s}$ with smallest eccentricity spectral spread.\\
\end{theorem}
\begin{theorem}
   For $s\geq 2,$  $n \geq 4s^2-5s+3,$ the graph $Wd_{n,\left\lfloor\frac{n-1}{s}\right\rfloor}^{s}$ is the unique graph in $\mathcal{W}d_n^s$ with the second smallest eccentricity spectral spread.
\end{theorem}
\section*{Acknowledgement}
The research of Anjitha Ashokan is supported by the University Grants Commission of India under the beneficiary code BININ05086971.
\bibliographystyle{plain}
 \bibliography{reference}

@article{finke1987quadratic,
 author = {Finke, Gerd and Burkard, Rainer E and Rendl, Franz},
 title = {Quadratic assignment problems},
 fjournal = {Ann. Discrete Math.},
 journal = {Ann. Discrete Math.},
 volume = {132},
 pages = {61--82},
 year = {1987}
}

@article{zbMATH01658464,
 author = {Gregory, David A. and Hershkowitz, Daniel and Kirkland, Stephen J.},
 title = {The spread of the spectrum of a graph},
 fjournal = {Linear Algebra and its Applications},
 journal = {Linear Algebra Appl.},
 issn = {0024-3795},
 volume = {332-334},
 pages = {23--35},
 year = {2001},
 language = {English},
 doi = {10.1016/S0024-3795(00)00086-0},
 zbMATH = {1658464},
 Zbl = {0978.05049}
}

@article{zbMATH07596746,
 author = {Pirzada, S. and Ganie, H. A. and Alhevaz, A. and Baghipur, M.},
 title = {On spectral spread of generalized distance matrix of a graph},
 fjournal = {Linear and Multilinear Algebra},
 journal = {Linear Multilinear Algebra},
 issn = {0308-1087},
 volume = {70},
 number = {15},
 pages = {2819--2835},
 year = {2022},
 language = {English},
 doi = {10.1080/03081087.2020.1814194},
 zbMATH = {7596746},
 Zbl = {1498.05173}
}

@article{zbMATH06096029,
 author = {Yu, Guanglong and Zhang, Hailiang and Lin, Huiqiu and Wu, Yarong and Shu, Jinlong},
 title = {Distance spectral spread of a graph},
 fjournal = {Discrete Applied Mathematics},
 journal = {Discrete Appl. Math.},
 issn = {0166-218X},
 volume = {160},
 number = {16-17},
 pages = {2474--2478},
 year = {2012},
 language = {English},
 doi = {10.1016/j.dam.2012.05.015},
 zbMATH = {6096029},
 Zbl = {1251.05100}
}

@article{zbMATH07843499,
 author = {Rather, Bilal Ahmad and Gao, Xing and Wang, Jianfeng},
 title = {Spectral spread and trace norm of eccentricity matrix of graphs},
 fjournal = {Discrete Applied Mathematics},
 journal = {Discrete Appl. Math.},
 issn = {0166-218X},
 volume = {352},
 pages = {9--19},
 year = {2024},
 language = {English},
 doi = {10.1016/j.dam.2024.03.020},
 zbMATH = {7843499},
 Zbl = {1536.05307}
}

@article{zbMATH07776306,
 author = {Jia, Xuanshi and Li, Xiaohong and Brunetti, Maurizio},
 title = {The eccentricity spread of weak-friendship graphs},
 fjournal = {DML. Discrete Mathematics Letters},
 journal = {DML, Discrete Math. Lett.},
 issn = {2664-2557},
 volume = {12},
 pages = {104--109},
 year = {2023},
 language = {English},
 doi = {10.47443/dml.2023.099},
 zbMATH = {7776306},
 Zbl = {1538.05174}
}

@article{zbMATH07404823,
 author = {Patel, Ajay Kumar and Selvaganesh, Lavanya and Pandey, Sanjay Kumar},
 title = {Energy and inertia of the eccentricity matrix of coalescence of graphs},
 fjournal = {Discrete Mathematics},
 journal = {Discrete Math.},
 issn = {0012-365X},
 volume = {344},
 number = {12},
 pages = {11},
 note = {Id/No 112591},
 year = {2021},
 language = {English},
 doi = {10.1016/j.disc.2021.112591},
 zbMATH = {7404823},
 Zbl = {1473.05183}
}

@article{zbMATH07683135,
 author = {Seeger, Alberto and Sossa, David},
 title = {Spectral radii of friendship graphs and their connected induced subgraphs},
 fjournal = {Linear and Multilinear Algebra},
 journal = {Linear Multilinear Algebra},
 issn = {0308-1087},
 volume = {71},
 number = {1},
 pages = {63--87},
 year = {2023},
 language = {English},
 doi = {10.1080/03081087.2021.2017836},
 zbMATH = {7683135},
 Zbl = {1512.05282}
}

@book {MR2882891,
    AUTHOR = {Brouwer, Andries E. and Haemers, Willem H.},
     TITLE = {Spectra of graphs},
    SERIES = {Universitext},
 PUBLISHER = {Springer, New York},
      YEAR = {2012},
     PAGES = {xiv+250},
      ISBN = {978-1-4614-1938-9},
   MRCLASS = {05-01 (05C50)},
  MRNUMBER = {2882891},
MRREVIEWER = {Silvia\ Gago},
       DOI = {10.1007/978-1-4614-1939-6},
       URL = {https://doi.org/10.1007/978-1-4614-1939-6},
}

@article{zbMATH06575690,
 author = {Liang, Yijuan and Zhou, Bo},
 title = {On the distance spread of cacti and bicyclic graphs},
 fjournal = {Discrete Applied Mathematics},
 journal = {Discrete Appl. Math.},
 issn = {0166-218X},
 volume = {206},
 pages = {195--202},
 year = {2016},
 language = {English},
 doi = {10.1016/j.dam.2016.02.006},
 zbMATH = {6575690},
 Zbl = {1335.05111}
}

@article{zbMATH07355975,
 author = {You, Lihua and Ren, Liyong and Yu, Guanglong},
 title = {Distance and distance signless {Laplacian} spread of connected graphs},
 fjournal = {Discrete Applied Mathematics},
 journal = {Discrete Appl. Math.},
 issn = {0166-218X},
 volume = {223},
 pages = {140--147},
 year = {2017},
 language = {English},
 doi = {10.1016/j.dam.2016.12.030},
 zbMATH = {7355975},
 Zbl = {1465.05109}
}

@article{zbMATH07904907,
 author = {Wang, Jian Feng and Lei, Xing Yu and Li, Shu Chao and Stani{\'c}, Zoran},
 title = {The complete classification of graphs whose second largest eigenvalue of the eccentricity matrix is less than 1},
 fjournal = {Acta Mathematica Sinica. English Series},
 journal = {Acta Math. Sin., Engl. Ser.},
 issn = {1439-8516},
 volume = {40},
 number = {7},
 pages = {1741--1766},
 year = {2024},
 language = {English},
 doi = {10.1007/s10114-024-2413-x},
 zbMATH = {7904907},
 Zbl = {1546.05090}
}

@article{zbMATH08028614,
 author = {Mahato, Iswar},
 title = {Characterization of trees with second minimum eccentricity energy},
 fjournal = {Discrete Applied Mathematics},
 journal = {Discrete Appl. Math.},
 issn = {0166-218X},
 volume = {369},
 pages = {78--87},
 year = {2025},
 language = {English},
 doi = {10.1016/j.dam.2025.02.036},
 zbMATH = {8028614},
 Zbl = {1562.05229}
}

@article{zbMATH08115120,
 author = {Song, Yuanfen and Brunetti, Maurizio and Wang, Jianfeng},
 title = {On graphs with third largest eccentricity eigenvalue in the interval {{\([ - 2, - 1 ]\)}}},
 fjournal = {Discrete Applied Mathematics},
 journal = {Discrete Appl. Math.},
 issn = {0166-218X},
 volume = {378},
 pages = {671--681},
 year = {2026},
 language = {English},
 doi = {10.1016/j.dam.2025.09.027},
 zbMATH = {8115120},
 Zbl = {1581.05124}
}

@article{zbMATH07726909,
 author = {Mahato, Iswar and Kannan, M. Rajesh},
 title = {Extremal problems for the eccentricity matrices of complements of trees},
 fjournal = {ELA. The Electronic Journal of Linear Algebra},
 journal = {Electron. J. Linear Algebra},
 issn = {1081-3810},
 volume = {39},
 pages = {339--354},
 year = {2023},
 language = {English},
 doi = {10.13001/ela.2023.7781},
 url = {journals.uwyo.edu/index.php/ela/article/view/7781},
 zbMATH = {7726909},
 Zbl = {1532.05108}
}

@article{zbMATH06987801,
 author = {Wang, Jianfeng and Lu, Mei and Belardo, Francesco and Randi{\'c}, Milan},
 title = {The anti-adjacency matrix of a graph: eccentricity matrix},
 fjournal = {Discrete Applied Mathematics},
 journal = {Discrete Appl. Math.},
 issn = {0166-218X},
 volume = {251},
 pages = {299--309},
 year = {2018},
 language = {English},
 doi = {10.1016/j.dam.2018.05.062},
 zbMATH = {6987801},
 Zbl = {1401.05102}
}
\end{document}